\documentclass[11pt]{amsart}
\usepackage[T1]{fontenc}
\usepackage[utf8]{inputenc}
\usepackage{lmodern,microtype,amssymb,mathtools}
\usepackage[margin=1in]{geometry}
\usepackage{bm}
\usepackage{tikz}
\usepackage{enumitem,needspace}
\usepackage[hidelinks]{hyperref}
\hypersetup{
  pdftitle={Sharp determinant inequalities and the Schatten trace class},
  pdfauthor={Daniel Galicer, Mariano Merzbacher, Damian Pinasco}
}
\setlist{topsep=3pt,itemsep=2pt,leftmargin=*}
\newtheorem{mainthm}{Theorem}

\newtheorem{maincor}{Corollary}

\newtheorem{theorem}{Theorem}[section]
\newtheorem{lemma}[theorem]{Lemma}
\newtheorem{proposition}[theorem]{Proposition}
\newtheorem{corollary}[theorem]{Corollary}
\theoremstyle{remark}
\newtheorem{remark}[theorem]{Remark}

\newcommand{\R}{\mathbb R}
\newcommand{\M}{\mathbf{M}_n(\R)}
\newcommand{\nball}{\mathbf{B}_{\mathbf{S}_1^n}}          
\newcommand{\OO}{\mathbf{O}(n)}
\newcommand{\GL}{\mathbf{GL}_n(\R)}

\newcommand{\sym}{\mathbin{\triangle}}
\newcommand{\ind}{\mathbf 1}
\newcommand{\norm}[1]{\lVert#1\rVert}
\newcommand{\ip}[2]{\langle#1,#2\rangle}
\newcommand{\trans}{^{\mathsf T}}
\newcommand{\rb}[2]{\begin{bmatrix} #1\trans \\ #2 \end{bmatrix}}
\newcommand{\srb}[2]{\bigl[\begin{smallmatrix} #1\trans \\ #2 \end{smallmatrix}\bigr]}
\newcommand{\Mr}{\mathbf{M}_{(n-1)\times n}(\R)}

\DeclareMathOperator{\vrad}{vrad}
\DeclareMathOperator{\tr}{tr}
\DeclareMathOperator{\diag}{diag}
\DeclareMathOperator{\supp}{supp}
\DeclareMathOperator{\conv}{conv}

\numberwithin{equation}{section}

\title[Sharp determinant inequalities]{Sharp Determinant Inequalities and the Schatten Trace Class}
\author{Daniel Galicer}
\address{Universidad Torcuato Di Tella. Departamento de Matem\'atica y
Estad\'istica. IMAS-CONICET. Av. Figueroa Alcorta 7350 (1428),
Buenos Aires, Argentina}
\email{dgalicer@utdt.edu}
\author{Mariano Merzbacher}
\address{Ciclo B\'asico Com\'un and Departamento de Matem\'atica, FCEN,
Universidad de Buenos Aires, Intendente Güiraldes 2160 (1428); and  Universidad Torcuato Di Tella.  Departamento de Matem\'atica y
Estad\'istica, Buenos Aires, Argentina.}
\email{mmerzbacher@cbc.uba.ar}
\author{Dami\'an Pinasco}
\address{Universidad Torcuato Di Tella. Departamento de Matem\'atica y
Estad\'istica. CONICET. Av. Figueroa Alcorta 7350 (1428),
Buenos Aires, Argentina}
\email{dpinasco@utdt.edu}
\date{}

\begin{document}
\begin{abstract}
We determine the maximal volume of a convex body of real
$n\times n$ matrices subject to a prescribed bound on the
absolute determinant, and show that the extremizers are
precisely the images of the Schatten trace norm ball under
left and right multiplication by invertible matrices.
We also establish a sharp determinant inequality for sums
of matrices drawn from measurable sets and characterize
all equality cases in the convex setting.
These results resolve a problem posed by T.~Chen concerning
the optimal constants in three determinant inequalities.
\end{abstract}
\maketitle

\section{Introduction}

How large can a convex body of matrices be if the absolute
determinant is bounded by one?

At first sight, the determinant constraint seems too weak
to impose a meaningful bound on volume. Indeed, while the
determinant measures how a linear map scales volume, it
provides no control over its norm: singular matrices can
have arbitrarily large norm. Consequently, for $n\ge 2$,
the set of $n\times n$ matrices satisfying $|\det A|\le 1$
is unbounded and nonconvex. Remarkably, convexity alone
turns out to be enough to obtain a sharp volume bound,
together with a complete characterization of the
extremizers.

The determinant itself suggests a natural candidate for
the extremal body. Let $\M$ denote the space of $n\times n$
real matrices, identified with $\R^{n^2}$ and equipped
with Lebesgue measure.
For $A\in\M$, let
$s_1(A),\ldots,s_n(A)$ denote its singular values.
Since $|\det A|=\prod_{i=1}^n s_i(A)$, the
arithmetic--geometric mean inequality gives
\begin{equation}\label{eq:amgm}
 |\det A|
 \le \left(\frac{1}{n}\sum_{i=1}^n s_i(A)\right)^n.
\end{equation}

This elementary observation leads naturally to the
\emph{trace class} $\mathbf{S}_1^n$, that is, the space $\M$
equipped with the trace norm
\[
 \norm A_{\mathbf{S}_1}
 =\tr\bigl((A\trans A)^{1/2}\bigr)
 =\sum_{i=1}^n s_i(A).
\]
We denote its unit ball by
$\nball=\{A\in\M:\norm A_{\mathbf{S}_1}\le1\}$.
By \eqref{eq:amgm}, every matrix in $n\nball$
satisfies $|\det A|\le1$. Thus the dilated trace
class ball $n\nball$ is a natural candidate for
maximizing volume.

There is also a natural symmetry to the problem.
Write $\GL$ for the group of invertible real $n\times n$ matrices
and $\OO$ for its orthogonal subgroup.
If $S,R\in\GL$ satisfy $|\det S\det R|=1$, the
transformation $A\mapsto SAR\trans$ preserves both
the absolute determinant and volume in $\M$.
Consequently, every body of the form
$S(n\nball)R\trans$ with $|\det S\det R|=1$
is another candidate for a maximizer.

Our first main result shows that these are precisely
the extremizers. A \emph{convex body} is a compact convex set with
nonempty interior, and $|E|$ denotes the Lebesgue measure of a
measurable set $E$ in its ambient space. For a nonempty compact set
$\mathbf{K}\subset\M$, write
$D(\mathbf{K})=\max_{A\in\mathbf{K}}|\det A|$.

\begin{mainthm}[Convex determinant--volume inequality]
\label{main:convex}
Every convex body $\mathbf{K}\subset\M$ satisfies
\begin{equation}\label{eq:convexmain}
 |\mathbf{K}|^{1/n^2}
 \le n\,|\nball|^{1/n^2}D(\mathbf{K})^{1/n}.
\end{equation}
Equality holds if and only if
\begin{equation}\label{eq:convexext}
 \mathbf{K}=S(n\nball)R\trans
 \qquad(S,R\in\GL).
\end{equation}
\end{mainthm}

In particular, every convex extremizer is symmetric about the origin, although no symmetry is assumed in the theorem.

There is a classical precedent for this phenomenon.
Macbeath \cite{Macbeath} showed that Euclidean balls
minimize the maximal volume of an inscribed polytope
with a prescribed number of vertices, among convex
bodies of fixed volume. Since simplex volumes are
expressed through determinants, this result connects
naturally with determinant inequalities for vectors,
a connection further explored by Chen \cite{Chen}
using rearrangement inequalities.

For matrices, Christ
\cite[Sublemma~14.1]{Christ} established a
determinant--volume inequality for symmetric convex
bodies in connection with the Hausdorff--Young
inequality. Chen later removed the symmetry
assumption and proved more general inequalities
involving arbitrary measurable sets of matrices.
He established three such inequalities and asked
for their optimal constants.

To state them, for nonempty sets
$\mathbf{E}_1,\ldots,\mathbf{E}_n\subset\M$, define
\[
 \Delta(\mathbf{E}_1,\ldots,\mathbf{E}_n)
 =\sup_{A_j\in \mathbf{E}_j}
 \left|\det\sum_{j=1}^n A_j\right|.
\]
Following Chen's notation, let
$\mathcal A_n$, $\mathcal B_n$, and $\mathcal C_n$
denote the optimal constants in
\begin{align}
 \Bigl(\prod_{j=1}^n|\lambda_j|\Bigr)|\mathbf{E}|^{1/n}
 &\le \mathcal A_n
       \Delta(\lambda_1 \mathbf{E},\ldots,\lambda_n \mathbf{E}),
 \label{eq:chenA}\\
 |\mathbf{K}|^{1/n}
 &\le \mathcal B_n D(\mathbf{K}),
 \label{eq:chenB}\\
 \prod_{j=1}^n|\mathbf{E}_j|^{1/n^2}
 &\le \mathcal C_n\Delta(\mathbf{E}_1,\ldots,\mathbf{E}_n).
 \label{eq:chenC}
\end{align}
Here $\mathbf{E},\mathbf{E}_1,\ldots,\mathbf{E}_n$ range over measurable
subsets of $\M$ of finite positive measure,
$\mathbf{K}$ ranges over convex bodies, and
\eqref{eq:chenA} holds for every choice of
nonzero real coefficients
$\lambda_1,\ldots,\lambda_n$.

Chen explicitly asked for the exact values of
$\mathcal A_n$, $\mathcal B_n$, and $\mathcal C_n$
\cite[Remarks~3(1)]{Chen}.
Theorem~\ref{main:convex} settles the convex-body
inequality \eqref{eq:chenB}. To address \eqref{eq:chenA}
and \eqref{eq:chenC},
we establish a sharp inequality for arbitrary
measurable sets, which also reveals the structure
of the equality cases when convexity is present.

\begin{mainthm}[Measurable determinant inequality]
\label{main:meas}
For measurable sets $\mathbf{E}_1,\ldots,\mathbf{E}_n\subset\M$ of finite
positive measure,
\begin{equation}\label{eq:measmain}
 \prod_{j=1}^n|\mathbf{E}_j|^{1/n^2}
 \le |\nball|^{1/n}\Delta(\mathbf{E}_1,\ldots,\mathbf{E}_n).
\end{equation}
The constant is optimal. If the $\mathbf{E}_j$ are convex bodies,
equality holds if and only if there exist $S,R\in\GL$ and
$Z_1,\ldots,Z_n\in\M$ such that
\begin{equation}\label{eq:tupleext}
 \mathbf{E}_j=Z_j+S\nball R\trans
 \quad(1\le j\le n),\qquad
 \sum_{j=1}^n Z_j=0.
\end{equation}
\end{mainthm}

Our two main theorems yield the following answer
to Chen's question.

\begin{maincor}[Chen's constants]\label{cor:chen}
The optimal constants are
\[
 \mathcal A_n=\mathcal C_n=|\nball|^{1/n},
 \qquad
 \mathcal B_n=n^n|\nball|^{1/n}.
\]
\end{maincor}

The asymptotic volume of Schatten balls was first
studied by Saint Raymond \cite{SaintRaymond}, with
the exact asymptotic constant later determined by
Kabluchko, Prochno, and Thäle
\cite{KabluchkoProchnoThale}. Their results give
\[
 \mathcal A_n=\mathcal C_n=n^{-(3/2+o(1))n},
 \qquad
 \mathcal B_n=n^{-(1/2+o(1))n}.
\]

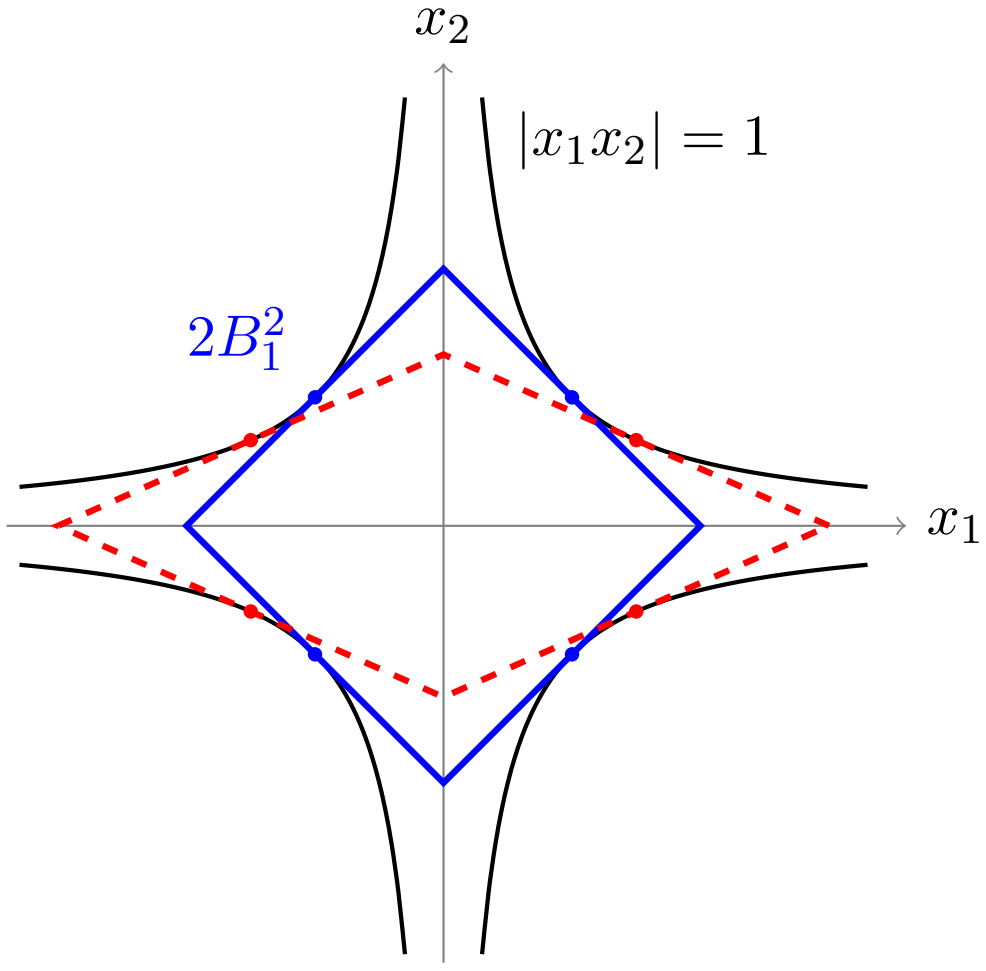
\begin{figure}[ht]
\centering
\begin{tikzpicture}[scale=0.85]
 \draw[->,gray] (-3.4,0) -- (3.6,0) node[right,black] {$x_1$};
 \draw[->,gray] (0,-3.4) -- (0,3.6) node[above,black] {$x_2$};
 \foreach \sx/\sy in {1/1,-1/1,-1/-1,1/-1}{
   \draw[thick,domain=0.3:3.3,samples=60,smooth]
     plot ({\sx*\x},{\sy/\x});
 }
 \node[right] at (0.4,3.0) {$|x_1x_2|=1$};
 \draw[very thick,blue] (2,0) -- (0,2) -- (-2,0) -- (0,-2) -- cycle;
 \draw[very thick,red,dashed] (3,0) -- (0,4/3) -- (-3,0) -- (0,-4/3) -- cycle;
 \foreach \px/\py in {1/1,-1/1,-1/-1,1/-1}{\fill[blue] (\px,\py) circle (1.6pt);}
 \foreach \px/\py in {1.5/0.6667,-1.5/0.6667,-1.5/-0.6667,1.5/-0.6667}{\fill[red] (\px,\py) circle (1.6pt);}
 \node[blue,above left] at (-1.05,1.05) {$2B_1^2$};
\end{tikzpicture}
\caption{The diagonal model for $n=2$. Both $2B_1^2$ (solid) and its
reciprocal stretching by $(\tfrac32,\tfrac23)$ (dashed) are extremizers:
they lie in $\{|x_1x_2|\le1\}$, have the same area, and each edge is
tangent to the hyperbola $|x_1x_2|=1$ at its midpoint.}
\label{fig:toy}
\end{figure}

\begin{remark}[A diagonal model]\label{rem:toy}
The commutative analogue of Theorem~\ref{main:convex} is elementary and
explains the role of $\nball$. Let $K\subset\R^n$ be a convex body with
$\max_{x\in K}\prod_i|x_i|\le1$. Writing $B_1^n=\{x\in\R^n:\sum_i|x_i|\le1\}$, we have
$|K|\le|nB_1^n|=(2n)^n/n!$.
Indeed, let $K_+=K\cap[0,\infty)^n$ and let $x^*\in K_+$ maximize
$\prod_ix_i$ on $K_+$ (if the maximum is zero, $K_+$ is a null set).
Since $\{y\in(0,\infty)^n:\prod_iy_i\ge\prod_ix_i^*\}$ is convex, the
tangent hyperplane $\sum_iy_i/x_i^*=n$ separates it from the convex set
$K_+$, so $K_+$ lies in a simplex of volume
$n^n\prod_ix_i^*/n!\le n^n/n!$; summing over the $2^n$ orthants gives the
claim.

As in the matrix case, the extremizer is not unique. A reciprocal
stretching $x\mapsto(\lambda_1x_1,\ldots,\lambda_nx_n)$ with
$\prod_i|\lambda_i|=1$ preserves both the volume and the constraint
$\prod_i|x_i|\le1$, so every image of $nB_1^n$ under such a map is also
an extremizer (see Figure~\ref{fig:toy}); matching the simplices along
the coordinate hyperplanes, one can check that these are the only ones.
These maps are the diagonal counterparts of
$A\mapsto SAR\trans$ with $|\det S\det R|=1$ in \eqref{eq:convexext}.

The diagonal case is an analogue rather than a special case of
Theorem~\ref{main:convex}, since diagonal matrices form a null set in
$\M$. Its proof already illustrates the role of a determinant contact.
The tangent hyperplane is the diagonal case of the contact inequalities
\eqref{eq:contactslab}, since for $T=\diag(x^*)$ and $A=\diag(y)$ we have
$\tr(T^{-1}A)=\sum_iy_i/x_i^*$. The decomposition into orthants, on the
other hand, does not extend to $\M$: the orthants of $\R^{n^2}$ bear no
relation to the determinant, and the zero set of the determinant does not
divide $\M$ into convex regions on which $\{|\det|\ge1\}$ is convex.
The fiber symmetrization of Section~\ref{ssec:sym} replaces this
decomposition.
\end{remark}

\subsection*{Outline of the main arguments}

The main tool in both proofs is a fiber symmetrization
particularly well suited to the determinant. 
This construction has its origins in the 
fiber combinations of convex sets introduced by McMullen
\cite{McMullen} and further developed in the
framework of Bianchi, Gardner, and Gronchi
\cite{BGG}. The particular symmetrization applied here was also used by
Haddad, Langharst, Putterman, Roysdon, and Ye
in \cite{HLPRY}. In connection with a
Rogers--Brascamp--Lieb--Luttinger type inequality
for matrices, Haddad \cite{Haddad} also observed that
the absolute value of the determinant is quasi-convex
along the corresponding fibers.

For a coordinate direction, say $u=e_1$, fix all rows except the
first; the admissible first rows form a fiber $F\subset\R^n$, which
the construction replaces by $(F-F)/2$. Unlike Steiner
symmetrization, the fibers are $n$-dimensional and their volumes may
grow, but by the Brunn--Minkowski inequality they cannot shrink, so
the total volume does not decrease. Since the determinant is linear
in the first row, every matrix in the symmetrized set has determinant
equal to half the difference of two determinants in the original set,
so $D(\mathbf{K})$ does not increase. Other directions are handled by
orthogonal changes of coordinates.

We begin with Theorem~\ref{main:convex}, proved in
Section~\ref{sec:thmA}. Successive symmetrizations
along the coordinate rows reduce the problem to
origin-symmetric convex bodies. A further
variational argument selects, among volume maximizers
under the determinant constraint in a fixed Frobenius ball, one
minimizing the square of the quadratic mean width. This orthogonally invariant
measure of size is well adapted to symmetrization:
its strict convexity detects missing symmetries.
This allows us to obtain a comparison body
$\mathbf{L}$, with
$|\mathbf{L}|\ge|\mathbf{K}|$ and
$D(\mathbf{L})\le D(\mathbf{K})$,
invariant under both left and right orthogonal
multiplication.

This invariance, together with convexity,
allows us to average the singular values of
any $A\in\mathbf{L}$, giving
\[
\frac{s_1(A)+\cdots+s_n(A)}{n}\,I
\in\mathbf{L}.
\]
After normalizing $D(\mathbf{K})=1$, the determinant constraint yields
$\norm A_{\mathbf{S}_1}\le n$, so that
$\mathbf{L}\subset n\nball$, proving
the sharp volume inequality.

For the equality case we use rank-one sections. Averaging $n$ matrices
$e_ix_i\trans$ converts the determinant bound on an extremizer into
a bound on the vector determinant $|\det(x_1,\ldots,x_n)|$. The
equality condition in the resulting vector inequality, obtained
from Petty's projection inequality, identifies the sections as dilates
of a single ellipsoid. In the corresponding coordinates the orthogonal
matrices themselves are averages of rank-one elements of the body.
Their contact hyperplanes recover the trace norm ball.

To apply this argument we only need the volumes of the sections in
one orthonormal basis. After the coordinate row symmetrizations these
sections coincide with row projections, whose volumes survive the
subsequent column symmetrizations. To undo a row symmetrization, we
show that at a rank-one base $bv\trans$ two determinant contacts
force the fiber to be displaced parallel to $v$; Fubini then recovers
the volumes of the transposed sections.

For Theorem~\ref{main:meas}, proved in
Section~\ref{sec:thmB}, the same symmetrization
is available, but convexity can no longer be used
to average matrices. We first work with Gaussian measures
whose densities tend to one. Maximizing the product of these
measures under the determinant constraint, and using Dubuc's
equality case of the Pr\'ekopa--Leindler inequality, forces the
fibers to be origin-symmetric almost everywhere. Taking the supports
of the resulting measures gives comparison sets invariant under
left and right orthogonal multiplication.

Once this invariance is established, the problem
can again be expressed in terms of singular values,
but a different kind of averaging takes the place
of convexity. For orthogonally invariant sets
$\mathbf{F}_1,\ldots,\mathbf{F}_n$ satisfying
$\Delta(\mathbf{F}_1,\ldots,\mathbf{F}_n)\le1$, we show that
\[
 \sum_{i=1}^n
 \left(\prod_{j=1}^n s_i(A_j)\right)^{1/n}
 \le1,
 \qquad A_j\in \mathbf{F}_j.
\]
Thus the diagonal matrix whose entries are the coordinatewise
geometric means of the singular values belongs to $\nball$. Passing to logarithmic singular values
turns these geometric means into arithmetic means.
The corresponding Gaussian density in logarithmic coordinates is
log-concave, so the Pr\'ekopa--Leindler inequality gives a sharp
weighted bound. Letting the Gaussian densities tend to one yields
the desired volume inequality.

Finally, for convex bodies, the equality cases
follow by applying Theorem~\ref{main:convex}
to their Minkowski sum and using the equality
conditions in the Brunn--Minkowski and
arithmetic--geometric mean inequalities.

For background on integral inequalities see \cite{AGA,Gardner},
and for convex geometry and Hausdorff convergence see
\cite{GICB,Schneider}. The case $n=1$ is immediate.
We assume $n\ge2$ in the matrix arguments below.

\subsection*{Notation}
The Frobenius inner product on $\M$ is $\ip AB_F=\tr(A\trans B)$, with
associated norm $\norm A_F=\sqrt{\tr(A\trans A)}$. We write vectors as
columns, denote by $|x|$ the Euclidean norm of a vector $x$, and use
boldface for sets of matrices. We call a set \emph{symmetric} if it is
symmetric about the origin.

\section{Convex-geometric preliminaries}\label{sec:prelim}

We use support functions in the symmetrization argument and projection
bodies in the equality case. We give the normalizations here in
dimension $d$, since the proof of Lemma~\ref{lem:vecdet} passes
from a Euclidean space to one of its hyperplanes.

Write $B_2^d$ for the Euclidean unit ball in $\R^d$,
$S^{d-1}=\partial B_2^d$ for its boundary, and
$\kappa_d=|B_2^d|$ for its volume. The measure $\sigma_d$ on
$S^{d-1}$ is surface measure normalized to have total mass one.
The volume radius of a convex body
$E\subset\R^d$ is $\vrad(E)=(|E|/\kappa_d)^{1/d}$,
the radius of the Euclidean ball of the same volume.
Recall that every origin-symmetric convex body $E\subset\R^d$
induces a norm on $\R^d$ through its Minkowski functional
$\norm{x}_E=\inf\{t>0:x\in tE\}$.
For a body containing the origin in its interior, the radial function
gives the distance to the boundary along each ray from the origin.
For the origin-symmetric body $E$ above, it is given by
\[
 \rho_E(u):=\max\{s\ge0:su\in E\}
 =\frac{1}{\norm{u}_E},
 \qquad u\in S^{d-1}.
\]
Since the surface area of $S^{d-1}$ is $d\kappa_d$,
integration in polar coordinates yields
\[
 \begin{aligned}
 |E|
 &=d\kappa_d\int_{S^{d-1}}\int_0^{\rho_E(u)}
       r^{d-1}\,dr\,d\sigma_d(u)\\
 &=\kappa_d\int_{S^{d-1}}\rho_E(u)^d\,d\sigma_d(u).
 \end{aligned}
\]
In particular,
\begin{equation}\label{eq:radial-volume}
 \vrad(E)^d
 =\int_{S^{d-1}}\rho_E(u)^d\,d\sigma_d(u).
\end{equation}

For a convex body $C\subset\R^d$, its support function in a unit
direction $u$ is $h_C(u)=\max_{x\in C}\langle x,u\rangle$.
If $C$ contains the origin in its interior, its polar body is
\[
 C^\circ:=\{x\in\R^d:\langle x,y\rangle\le1
 \text{ for every }y\in C\}.
\]
Along the ray in direction $u\in S^{d-1}$, the defining inequalities
for $C^\circ$ give $\rho_{C^\circ}(u)=1/h_C(u)$.

The projection body $\Pi E$ of a convex body $E\subset\R^d$
is the origin-symmetric convex body whose support function is
given by
\[
 h_{\Pi E}(u)=|P_{u^\perp}E|_{d-1},
 \qquad u\in S^{d-1},
\]
where $P_{u^\perp}$ denotes the orthogonal projection onto
$u^\perp$ and $|\cdot|_{d-1}$ stands for the
$(d-1)$-dimensional Lebesgue measure.

Petty's projection inequality \cite{Petty} (see also \cite[Theorem~C]{Lutwak}) states
that, for every convex body $E\subset\R^d$, $d\ge2$,
\[
 |E|^{d-1}|(\Pi E)^\circ|
 \le
 |B_2^d|^{d-1}|(\Pi B_2^d)^\circ|
 =\left(\frac{\kappa_d}{\kappa_{d-1}}\right)^d,
\]
with equality if and only if $E$ is an ellipsoid.

For our purposes, it will be convenient to express this inequality
in terms of the normalized support function
\[
 b_E(u):=\frac{h_{\Pi E}(u)}{\kappa_{d-1}}
 =\frac{|P_{u^\perp}E|_{d-1}}{\kappa_{d-1}},
 \qquad u\in S^{d-1}.
\]
The normalization is chosen so that $b_{B_2^d}\equiv1$.
Since the radial function of $(\Pi E)^\circ$ is the reciprocal
of $h_{\Pi E}$, it follows from \eqref{eq:radial-volume} that
\[
 \begin{aligned}
 |(\Pi E)^\circ|
 &=\kappa_d\int_{S^{d-1}}
       \rho_{(\Pi E)^\circ}(u)^d\,d\sigma_d(u)\\
 &=\frac{\kappa_d}{\kappa_{d-1}^d}
       \int_{S^{d-1}}b_E(u)^{-d}\,d\sigma_d(u).
 \end{aligned}
\]
When $\vrad(E)=1$, we have $|E|=\kappa_d$.
Substituting the last identity into Petty's inequality and canceling
the common factor $(\kappa_d/\kappa_{d-1})^d$ gives
\begin{equation}\label{eq:normalized-petty}
 \int_{S^{d-1}}b_E(u)^{-d}\,d\sigma_d(u)\le1,
\end{equation}
with equality if and only if $E$ is an ellipsoid.

\section{Proof of Theorem~\ref{main:convex}}
\label{sec:thmA}

We first prove the inequality, then classify the extremizers.
The symmetrization introduced below will also be used for
Theorem~\ref{main:meas}.

\subsection{A fiber symmetrization adapted to the determinant}
\label{ssec:sym}

We use the fiber symmetrization of Haddad, Langharst,
Putterman, Roysdon, and Ye
\cite[Definition~5 and Proposition~5.2]{HLPRY};
the extension to compact sets is discussed in
\cite[Remark~1]{HLPRY}.

We first fix all rows except the first and describe the operation on
that row. An orthogonal change of coordinates then gives the
symmetrization in an arbitrary direction.

\smallskip
\noindent\emph{Block notation.}
We write every $A\in\M$ as
\begin{equation}\label{eq:decomp}
 A=\rb rZ,\qquad r\in\R^n,\quad Z\in\Mr,
\end{equation}
where $r\trans$ is the first row and $Z=Z(A)$ is the
$(n-1)\times n$ matrix obtained by deleting it. We call $Z(A)$
the \emph{base} of $A$. In these coordinates
Lebesgue measure on $\M$ is the product of Lebesgue measures
on $\R^n$ and on $\Mr\cong\R^{(n-1)n}$, and
$\norm A_F^2=|r|^2+\norm Z_F^2$. The reflection $R_1=\diag(-1,1,\ldots,1)$
acts by left multiplication as $R_1\srb rZ=\srb{(-r)}Z$: it
reverses the sign of the first row and leaves the base
unchanged. Finally, expanding the determinant along the first
row shows that, for fixed $Z$,
\begin{equation}\label{eq:rowlinear}
 r\longmapsto\det\rb rZ \quad\text{is linear.}
\end{equation}

\smallskip
\noindent\emph{Fibers and symmetrization in the first row.}
For a compact set $\mathbf{K}\subset\M$ and $Z\in\Mr$, the
corresponding \emph{fiber} is
\[
 \mathbf{K}_Z=\Bigl\{r\in\R^n:\rb rZ\in\mathbf{K}\Bigr\}.
\]
It records all possible first rows of matrices in $\mathbf{K}$
with base $Z$. 
We write
\[
 Z(\mathbf{K})=\{Z(A):A\in\mathbf{K}\}
 =\{Z\in\Mr:\mathbf{K}_Z\ne\emptyset\}
\]
for the \emph{base projection} of $\mathbf{K}$, the set of bases with
nonempty fiber.

We define
\[
 S_{e_1}\mathbf{K}
 =\Bigl\{\rb{\bigl(\tfrac12(r-s)\bigr)}{Z}:
 \rb rZ,\ \rb sZ\in\mathbf{K}\Bigr\}.
\]
Equivalently, $S_{e_1}\mathbf{K}$ is the image of the compact set
\[
 \mathcal C
 =\{(A,B)\in\mathbf{K}\times\mathbf{K}:Z(A)=Z(B)\}
\]
under the linear map $(A,B)\longmapsto\tfrac12(A+R_1B)$, and its
fibers are
\begin{equation}\label{eq:symdef}
 (S_{e_1}\mathbf{K})_Z=\tfrac12(\mathbf{K}_Z-\mathbf{K}_Z)
 =\bigl\{\tfrac12(r-s):r,s\in\mathbf{K}_Z\bigr\}.
\end{equation}
Only the first row changes; empty fibers remain empty. Every symmetrized fiber is origin-symmetric, although for a general compact set it need not be convex. In particular $S_{e_1}\mathbf{K}$ is invariant under left
multiplication by $R_1$.

\smallskip
\noindent\emph{Arbitrary directions.}
For a unit vector $u\in\R^n$ let $R_{u^\perp}=I-2uu\trans$ be the
reflection across $u^\perp$, so that $R_{e_1^\perp}=R_1$. Choose
$Q\in\OO$ with $Qu=e_1$ and set
\begin{equation}\label{eq:symu}
 S_u\mathbf{K}=Q\trans S_{e_1}(Q\mathbf{K}).
\end{equation}
This does not depend on the choice of $Q$: two such matrices
differ by a factor $\diag(1,V)$ with $V\in\mathbf{O}(n-1)$, and
left multiplication by $\diag(1,V)$ maps $\srb rZ$ to $\srb r{VZ}$,
so it permutes the fibers without changing them and commutes
with $S_{e_1}$. Transporting the description of $S_{e_1}$, we
see that $S_u\mathbf{K}$ is the image of
\[
 \{(A,B)\in\mathbf{K}\times\mathbf{K}:
       (I-uu\trans)A=(I-uu\trans)B\}
\]
under $(A,B)\longmapsto\tfrac12(A+R_{u^\perp}B)$, and that
$S_u\mathbf{K}$ is invariant under left multiplication by
$R_{u^\perp}$. In this formulation, $S_u$ fixes the component of
each column orthogonal to $u$ and symmetrizes the row
$u\trans A$.

Finally, we define the corresponding column
symmetrization by $S_u^{\mathrm{col}}\mathbf{K}=\bigl(S_u(\mathbf{K}\trans)\bigr)\trans$.
Thus, $S_u$ acts on the row components of matrices,
while $S_u^{\mathrm{col}}$ performs the analogous operation
on their column components.

All the quantities we consider are invariant under the
orthogonal change of coordinates in \eqref{eq:symu}. We record
this once, since it allows us to carry out every computation
for $u=e_1$.

\begin{lemma}[Equivariance]\label{lem:equivariance}
Let $\mathbf{K}\subset\M$ be a nonempty compact set, let $u$ be a unit vector and let
$Q\in\OO$. Then
\begin{enumerate}[label=(\alph*)]
\item $S_{Qu}(Q\mathbf{K})=Q\,S_u\mathbf{K}$ and
 $R_{(Qu)^\perp}=QR_{u^\perp}Q\trans$;
\item $|Q\mathbf{K}|=|\mathbf{K}|$, $D(Q\mathbf{K})=D(\mathbf{K})$, and
 $d_H(Q\mathbf{K},Q\mathbf{L})=d_H(\mathbf{K},\mathbf{L})$ for every compact
 $\mathbf{L}$, where $d_H$ is the Hausdorff distance. Moreover, $Q(n\nball)=n\nball$;
\item for compact sets $\mathbf{K}_1,\ldots,\mathbf{K}_n$,
 $\Delta(Q\mathbf{K}_1,\ldots,Q\mathbf{K}_n)=\Delta(\mathbf{K}_1,\ldots,\mathbf{K}_n)$;
\item if $T\in\M$ is invertible, then
 $\tr\bigl((QT)^{-1}QA\bigr)=\tr(T^{-1}A)$ for all $A\in\M$.
\end{enumerate}
The same statements hold for $S_u^{\mathrm{col}}$ and right multiplication by $Q\trans$.
\end{lemma}

\begin{proof}
(a) If $Q'\in\OO$ satisfies $Q'u=e_1$, then $Q'Q\trans$ maps $Qu$ to
$e_1$, so by \eqref{eq:symu}
$S_{Qu}(Q\mathbf{K})=Q(Q')\trans S_{e_1}(Q'\mathbf{K})=Q\,S_u\mathbf{K}$.
The identity for the reflections is immediate.
(b) Left multiplication by $Q$ is an isometry of $(\M,\norm\cdot_F)$ and
preserves $|\det|$ and the singular values.
(c) $\det\bigl(\sum_jQA_j\bigr)=\det Q\,\det\bigl(\sum_jA_j\bigr)$.
(d) $(QT)^{-1}QA=T^{-1}A$.
The column statements follow by transposition.
\end{proof}

As we show in the following lemma, the
Brunn--Minkowski inequality ensures that this
symmetrization does not decrease volume. Under our identification
of $\M$ with $\R^{n^2}$, the Euclidean unit ball is
$\mathbf{B}_2^{n^2}=\{A\in\M:\tr(A\trans A)\le1\}$,
and its unit sphere is $\mathbf{S}^{n^2-1}=\partial\mathbf{B}_2^{n^2}$.

\Needspace{8\baselineskip}

\begin{lemma}\label{lem:symbasic}
Let $\mathbf{K}\subset\M$ be a nonempty compact set.
Then
\begin{enumerate}[label=(\alph*)]
\item $S_u\mathbf{K}$ is compact, $|S_u\mathbf{K}|\ge|\mathbf{K}|$, and
 $S_u\mathbf{K}\subset\tfrac12(\mathbf{K}+R_{u^\perp}\mathbf{K})$; in particular,
 $\mathbf{K}\subset\rho\mathbf{B}_2^{n^2}$ implies $S_u\mathbf{K}\subset\rho\mathbf{B}_2^{n^2}$;
\item $S_u\mathbf{K}$ is convex if $\mathbf{K}$ is convex, and symmetric
 if $\mathbf{K}$ is symmetric;
\item $D(S_u\mathbf{K})\le D(\mathbf{K})$.
\end{enumerate}
The same conclusions hold for the column symmetrization
$S_u^{\mathrm{col}}$, with $R_{u^\perp}\mathbf{K}$ replaced by
$\mathbf{K}R_{u^\perp}$ in (a).
\end{lemma}

\begin{proof}
By Lemma~\ref{lem:equivariance} it suffices to treat $u=e_1$.
The representation of $S_{e_1}\mathbf{K}$ as a linear image
of the compact set $\mathcal C$ gives compactness and the inclusion
in (a). It also gives (b), since $\mathcal C$ is convex or symmetric
whenever $\mathbf{K}$ is. The containment in $\rho\mathbf{B}_2^{n^2}$ follows from
the same inclusion, because $R_1$ is orthogonal and $\mathbf{B}_2^{n^2}$
is convex.

For the volume assertion, we recall the standard argument
\cite[Proposition~5.2 and Remark~1]{HLPRY}; see also
\cite[Lemma~3.1]{Ulivelli}. In the coordinates
\eqref{eq:decomp}, Fubini's theorem, \eqref{eq:symdef}, and the
Brunn--Minkowski inequality \cite{AGA} applied to each nonempty
fiber give
\[
 |S_{e_1}\mathbf{K}|
 =\int_{\Mr}
   \left|\frac{\mathbf{K}_Z-\mathbf{K}_Z}{2}\right|\,dZ
 \ge\int_{\Mr}|\mathbf{K}_Z|\,dZ
 =|\mathbf{K}|,
\]
completing the proof of (a).

For (c), let $\srb rZ,\srb sZ\in\mathbf{K}$. By \eqref{eq:rowlinear},
\[
 \left|\det\rb{\bigl(\tfrac12(r-s)\bigr)}{Z}\right|
 =\frac12\left|\det\rb rZ-\det\rb sZ\right|
 \le D(\mathbf{K}).
\]
Taking the supremum over these pairs proves (c).

The column statements follow by transposition.
\end{proof}

\subsection{The symmetric case}
\label{ssec:symmetric}

For a nonempty origin-symmetric compact convex set $\mathbf{K}\subset\M$,
let $h_{\mathbf{K}}(U)=\max_{A\in\mathbf{K}}\ip AU_F$
denote its support function with respect to the Frobenius inner product.
We use the spherical probability measure $\sigma_{n^2}$ of
Section~\ref{sec:prelim} on $\mathbf{S}^{n^2-1}$.
The quadratic mean width of $\mathbf{K}$ is
\[
w_2(\mathbf{K})
=2\left(
\int_{\mathbf{S}^{n^2-1}}h_{\mathbf{K}}(U)^2
\,d\sigma_{n^2}(U)
\right)^{1/2}.
\]

The square of the quadratic mean width is
particularly well suited to our symmetrization
argument. While ordinary mean width is preserved
by Minkowski symmetrization, its quadratic
counterpart detects the failure of reflection
invariance. Indeed, by Lemma~\ref{lem:symbasic}(a)
and (b), $S_u\mathbf{K}$ is symmetric and $S_u\mathbf{K} \subset
\tfrac12(\mathbf{K}+R_{u^\perp}\mathbf{K})$. Consequently,
\[
0\le h_{S_u\mathbf{K}}
\le\tfrac12\bigl(
h_{\mathbf{K}}+
h_{R_{u^\perp}\mathbf{K}}
\bigr).
\]
Since $R_{u^\perp}$ is a Euclidean isometry,
$w_2(R_{u^\perp}\mathbf{K})=w_2(\mathbf{K})$.
Squaring and integrating, the parallelogram
identity yields
\begin{equation}\label{eq:energydrop}
\begin{aligned}
w_2(S_u\mathbf{K})^2
&\le
\int_{\mathbf{S}^{n^2-1}}
\bigl(
h_{\mathbf{K}}(U)
+h_{R_{u^\perp}\mathbf{K}}(U)
\bigr)^2
\,d\sigma_{n^2}(U)\\
&=w_2(\mathbf{K})^2
-\int_{\mathbf{S}^{n^2-1}}
\bigl(
h_{\mathbf{K}}(U)
-h_{R_{u^\perp}\mathbf{K}}(U)
\bigr)^2
\,d\sigma_{n^2}(U).
\end{aligned}
\end{equation}
In particular, equality
$w_2(S_u\mathbf{K})=w_2(\mathbf{K})$
forces the last integral to vanish.
By continuity of support functions, this implies
$\mathbf{K}=R_{u^\perp}\mathbf{K}$.
Thus symmetrization strictly decreases the
quadratic mean width unless the body is already
invariant under the corresponding reflection.

The same argument applies to column symmetrization,
with $S_u^{\mathrm{col}}\mathbf{K}$ and
$\mathbf{K}R_{u^\perp}$ in place of
$S_u\mathbf{K}$ and $R_{u^\perp}\mathbf{K}$,
respectively.

\begin{proposition}\label{prop:symmetricineq}
Inequality \eqref{eq:convexmain} holds for every symmetric convex body.
\end{proposition}

\begin{proof}
Normalize $D(\mathbf{K})=1$ and choose a Euclidean ball $\rho\mathbf{B}_2^{n^2}$ containing
$\mathbf{K}$. Consider the class $\mathcal K$ of nonempty symmetric convex compact sets
$\mathbf{L}\subset\rho\mathbf{B}_2^{n^2}$ with $D(\mathbf{L})\le1$. By the Blaschke selection theorem \cite{Schneider}
and continuity of $D$, this class is compact in the Hausdorff metric.
Volume is continuous on this class, and Hausdorff convergence gives
uniform convergence of support functions on
$\mathbf{S}^{n^2-1}$. Thus $w_2^2$ is continuous as well. We may therefore choose
$\mathbf{L}\in\mathcal K$ of maximal volume and, among those, of minimal
squared quadratic mean width. Its volume is at least $|\mathbf{K}|>0$.

By Lemma~\ref{lem:symbasic}, $S_u\mathbf{L}\in\mathcal K$ and
$|S_u\mathbf{L}|\ge|\mathbf{L}|$. Maximality of volume makes
$S_u\mathbf{L}$ another volume maximizer; minimality of $w_2^2$ and
\eqref{eq:energydrop} then force
$\mathbf{L}=R_{u^\perp}\mathbf{L}$ for every unit vector $u$. The same argument with column
symmetrizations gives $\mathbf{L}=\mathbf{L}R_{u^\perp}$. Since reflections generate the
orthogonal group (the Cartan--Dieudonn\'e theorem; see, e.g.,
\cite[Theorem~3.20]{Artin}), $U\mathbf{L}V=\mathbf{L}$ for all $U,V\in\OO$. For $A\in\mathbf{L}$ and $0\le k<n$, orthogonal invariance puts the
cyclically shifted diagonal matrices
\[
\Sigma_k=\diag\bigl(s_{1+k}(A),\ldots,s_{n+k}(A)\bigr)
\]
in $\mathbf{L}$, where the indices are taken modulo $n$. Each singular
value occurs exactly once in every diagonal position, so convexity gives
\[
 \frac1n\sum_{k=0}^{n-1}\Sigma_k
 =\frac{\norm A_{\mathbf{S}_1}}n\,I\in\mathbf{L}.
\]
The determinant bound gives $(\norm A_{\mathbf{S}_1}/n)^n\le1$, that is,
$\norm A_{\mathbf{S}_1}\le n$. Hence $\mathbf{L}\subset n\nball$, and
$|\mathbf{K}|\le|\mathbf{L}|\le|n\nball|$. Undoing the normalization proves
\eqref{eq:convexmain}.
\end{proof}

\subsection{Removing the symmetry assumption}
\label{ssec:nonsym}

Let $e_1,\ldots,e_n$ be the coordinate vectors and apply
$S_{e_1},\ldots,S_{e_n}$ in this order to a convex body $\mathbf{K}$. The
$i$th operation produces a body invariant under $R_{e_i^\perp}$, the change
of sign of the $i$th row. For $i\ne j$ the reflection $R_{e_i^\perp}$ is
orthogonal and fixes $e_j$, so Lemma~\ref{lem:equivariance}(a) gives
$R_{e_i^\perp}S_{e_j}\mathbf{K}=S_{e_j}(R_{e_i^\perp}\mathbf{K})$, and later
operations preserve the symmetries already obtained. The
final convex body $\mathbf{L}=S_{e_n}\cdots S_{e_1}\mathbf{K}$ is therefore invariant
under $R_{e_1^\perp}\cdots R_{e_n^\perp}=-I$, i.e.\ it is symmetric.
Lemma~\ref{lem:symbasic} and Proposition~\ref{prop:symmetricineq} give
\[
 |\mathbf{K}|\le|\mathbf{L}|\le|n\nball|\,D(\mathbf{L})^n\le|n\nball|\,D(\mathbf{K})^n.
\]
This proves inequality \eqref{eq:convexmain} for all convex bodies.
The bodies in \eqref{eq:convexext} attain equality by the invariance
under $A\mapsto SAR\trans$. We turn to the converse.

\subsection{Determinants of vectors and rank-one sections}
\label{ssec:rankone}

We call a convex body $\mathbf{K}\subset\M$ a \emph{normalized extremizer} if
$D(\mathbf{K})=1$ and $|\mathbf{K}|=|n\nball|$. By
Lemma~\ref{lem:symbasic} and \eqref{eq:convexmain}, each row or column
symmetrization of a normalized extremizer is again a normalized
extremizer. A \emph{contact} is a matrix $T\in\mathbf{K}$ with
$|\det T|=1$. Convexity gives, for every $A\in\mathbf{K}$,
\begin{equation}\label{eq:contactslab}
 \tr(T^{-1}A)\le n.
\end{equation}
Indeed, the function
\[
 f(t):=\det(I+t(T^{-1}A-I))
 =\frac{\det((1-t)T+tA)}{\det T}
\]
satisfies $f(t)\le 1$ for every $t\in[0,1]$ and $f(0)=1$.
Consequently, its right derivative at zero is nonpositive.
Since $\left.\frac{d}{dt}\det(I+tB)\right|_{t=0}=\tr(B)$, we obtain
$f'(0)=\tr(T^{-1}A-I)=\tr(T^{-1}A)-n\le0$, as claimed.

We shall combine \eqref{eq:contactslab} with the identity
\begin{equation}\label{eq:nucleardual}
 \max_{U\in\OO}\tr(U\trans A)=\norm A_{\mathbf{S}_1}.
\end{equation}
To verify it, let $A=V\Sigma W\trans$ be a singular value decomposition
of $A$, where $V,W\in\OO$ and
$\Sigma=\diag(s_1(A),\ldots,s_n(A))$.
By the cyclicity of the trace, for every $U\in\OO$,
\[
 \tr(U\trans A)
 =\tr(W\trans U\trans V\Sigma)
 =\sum_{j=1}^n (W\trans U\trans V)_{jj}s_j(A)
 \le \sum_{j=1}^n s_j(A)
 =\norm A_{\mathbf{S}_1},
\]
where the inequality follows from the fact that the diagonal
entries of an orthogonal matrix are bounded above by one.
Equality is attained by taking $U=VW\trans$.

Consequently, a normalized extremizer $\mathbf{K}$ that contains
every orthogonal matrix equals $n\nball$. Indeed, each $U\in\OO$ is
then a contact with $U^{-1}=U\trans$, so \eqref{eq:contactslab} and
\eqref{eq:nucleardual} give $\norm A_{\mathbf{S}_1}\le n$ for every
$A\in\mathbf{K}$, that is, $\mathbf{K}\subset n\nball$. Since these
two convex bodies have the same volume, they coincide.

We shall produce these contacts by averaging rank-one matrices.
The determinant of such an average is governed by a vector
inequality. We use the normalization of Petty's inequality from
Section~\ref{sec:prelim} to identify its equality cases.

The determinant inequality in the following lemma is due to Chen
\cite[(2.27)]{Chen}, who proved it in the more general setting of
measurable sets. It can also be derived from the multilinear version
of Busemann's random simplex inequality
(see \cite[Theorem~1.1]{SaroglouWannerer}) by passing to the limit
as $p\to\infty$. When all the bodies coincide, $E_1=\cdots=E_d$, the equality
case was characterized by McKinney \cite{McKinney} for
origin-symmetric convex bodies. Beyond the inequality itself,
it is important to have a complete understanding of its equality
cases. To the best of our knowledge, such a characterization
in the general multilinear setting is new. We provide a proof
based on Petty's projection inequality that establishes both
the inequality and the characterization of its extremizers.

\begin{lemma}\label{lem:vecdet}
For convex bodies $E_1,\ldots,E_d\subset\R^d$,
\[
 M:=\max_{x_i\in E_i}|\det(x_1,\ldots,x_d)|
 \ \ge\ \prod_{i=1}^d\vrad(E_i).
\]
Equality holds precisely when the $E_i$ are positive dilates
of a common ellipsoid centered at the origin.
\end{lemma}

\begin{proof}
By multilinearity, replacing any $E_i$ by
$\conv(E_i\cup(-E_i))$ does not change $M$. Moreover, this
replacement strictly increases the volume of $E_i$ unless
$E_i=-E_i$. Thus, it suffices to establish the inequality for
origin-symmetric convex bodies, and equality necessarily
requires each $E_i$ to be origin-symmetric.

By rescaling each body separately, we may also assume without
loss of generality that $\vrad(E_i)=1$ for every
$i=1,\ldots,d$.

We argue by induction on $d$, the one-dimensional assertion
being immediate. Suppose that $d\ge2$ and that the inequality
holds in dimension $d-1$. For the normalized projection volumes,
write $b_i(u)=b_{E_i}(u)=|P_{u^\perp}E_i|_{d-1}/\kappa_{d-1}$
for $1\le i\le d$.
Fix $u\in S^{d-1}$ and take $x_1=\rho_{E_1}(u)u\in E_1$.
Writing the vectors in an orthonormal basis whose first vector
is $u$ and expanding the determinant along its first column,
we obtain
\[
 |\det(x_1,\ldots,x_d)|
 =
 \rho_{E_1}(u)
 |\det(P_{u^\perp}x_2,\ldots,P_{u^\perp}x_d)|,
\]
where the determinant on the right is taken in the
$(d-1)$-dimensional Euclidean space $u^\perp$.

Taking the maximum over $x_i\in E_i$, $i=2,\ldots,d$,
and applying the induction hypothesis to the projected bodies
$P_{u^\perp}E_2,\ldots,P_{u^\perp}E_d$, we get
\[
 \begin{aligned}
 M
 &\ge \rho_{E_1}(u)\prod_{i=2}^d
       \vrad(P_{u^\perp}E_i)\\
 &=\rho_{E_1}(u)\prod_{i=2}^d b_i(u)^{1/(d-1)},
 \end{aligned}
\]
where the volume radii of the projected bodies are computed
in dimension $d-1$. Rearranging this inequality and applying
the arithmetic--geometric mean inequality, we obtain
\begin{equation}\label{eq:vecdet-pointwise}
 \rho_{E_1}(u)^d
 \le M^d\prod_{i=2}^d b_i(u)^{-d/(d-1)}
 \le \frac{M^d}{d-1}\sum_{i=2}^d b_i(u)^{-d}.
\end{equation}

We integrate over $S^{d-1}$. Since $\vrad(E_i)=1$ for every $i$,
\eqref{eq:radial-volume} evaluates the radial integral for $E_1$,
and \eqref{eq:normalized-petty} bounds each projection integral for
$E_2,\ldots,E_d$. This gives
\begin{equation}\label{eq:vecdet-chain}
 \begin{aligned}
 1
 &=\int_{S^{d-1}}\rho_{E_1}(u)^d\,d\sigma_d(u)\\
 &\le M^d\int_{S^{d-1}}
       \prod_{i=2}^d b_i(u)^{-d/(d-1)}\,d\sigma_d(u)\\
 &\le \frac{M^d}{d-1}\sum_{i=2}^d
       \int_{S^{d-1}}b_i(u)^{-d}\,d\sigma_d(u)\\
 &\le M^d.
 \end{aligned}
\end{equation}
Hence $M\ge1$, which proves the desired inequality.

We now turn to the equality case. Suppose that $M=1$.
Then all the inequalities in \eqref{eq:vecdet-chain}
are equalities. In particular,
\[
 \int_{S^{d-1}}b_i(u)^{-d}\,d\sigma_d(u)=1,
 \qquad i=2,\ldots,d.
\]
By the equality condition in Petty's projection inequality,
each $E_i$, $i=2,\ldots,d$, is an ellipsoid. Permuting the
roles of the bodies, we conclude that every $E_i$ is an
origin-centered ellipsoid.

Observe that applying a common linear transformation
$S\colon\R^d\to\R^d$ with $|\det S|=1$ to all the bodies
preserves both their volume radii and the value of $M$.
Since $E_1$ is an origin-centered ellipsoid of volume
$\kappa_d$, we may therefore assume, after such a
transformation, that $E_1=B_2^d$.

In particular, $\rho_{E_1}\equiv b_1\equiv1$. Since $M=1$,
equality in \eqref{eq:vecdet-chain}, together with the
continuity of the functions involved, implies that both
inequalities in \eqref{eq:vecdet-pointwise} are equalities
at every $u\in S^{d-1}$. Hence
\[
 1=\prod_{i=2}^d b_i(u)^{-d/(d-1)}
   =\frac{1}{d-1}\sum_{i=2}^d b_i(u)^{-d}.
\]
By the equality condition in the arithmetic--geometric
mean inequality, all the numbers $b_i(u)^{-d}$,
$i=2,\ldots,d$, coincide. Since their arithmetic mean
is one, $b_i(u)=1$ for $i=2,\ldots,d$ and every $u\in S^{d-1}$.
Together with $b_1\equiv1$, this gives $b_i\equiv1$ for all $i$.

Finally, applying \eqref{eq:vecdet-pointwise} with any
index $j$ in place of the distinguished index $1$, we obtain
\[
 \rho_{E_j}(u)^d
 \le \prod_{\substack{i=1\\i\ne j}}^d
       b_i(u)^{-d/(d-1)}
 =1,
 \qquad u\in S^{d-1}.
\]
Therefore $E_j\subset B_2^d$ for every $j=1,\ldots,d$.
Since $|E_j|=\kappa_d=|B_2^d|$, it follows that
$E_1=\cdots=E_d=B_2^d$.
Undoing the common linear transformation and the individual
rescalings, we conclude that the original bodies are positive
dilates of a common ellipsoid centered at the origin.

Conversely, suppose that $E_i=a_iSB_2^d$, where $a_i>0$
and $S\colon\R^d\to\R^d$ is invertible. By Hadamard's
inequality, with equality attained at an orthonormal basis,
\[
 \begin{aligned}
 M
 &=|\det S|\prod_{i=1}^d a_i
   \max_{y_i\in B_2^d}|\det(y_1,\ldots,y_d)|\\
 &=|\det S|\prod_{i=1}^d a_i
 =\prod_{i=1}^d\vrad(E_i).
 \end{aligned}
\]
This completes the proof.
\end{proof}

For a unit vector $u\in\R^n$, we define the rank-one section
\[
 E_u(\mathbf{K}):=\{x\in\R^n:ux\trans\in\mathbf{K}\}.
\]
In the terminology of Section~\ref{ssec:sym}, this is precisely
the fiber of $\mathbf{K}$ in direction $u$ corresponding to
the zero base $Z=0$. Indeed, choosing $Q\in\OO$ such that
$Qu=e_1$, we have $E_u(\mathbf{K})=(Q\mathbf{K})_0$,
since $Q(ux\trans)=e_1x\trans$ is the matrix whose first row
is $x\trans$ and whose remaining rows are zero.
In particular, $E_{e_1}(\mathbf{K})=\mathbf{K}_0$.
The next criterion uses only the sections associated with one
orthonormal basis.

\begin{lemma}\label{lem:frametest}
Let $\mathbf{K}$ be a normalized extremizer. If its $n$ coordinate
sections are convex bodies satisfying
\begin{equation}\label{eq:frametest}
 \prod_{i=1}^n\vrad(E_{e_i}(\mathbf{K}))\ge n^n,
\end{equation}
then $\mathbf{K}=S(n\nball)R\trans$ with $|\det S\det R|=1$. The same
criterion holds for $E_{e_i}(\mathbf{K}\trans)$.
\end{lemma}
\begin{proof}
Take $x_i\in E_{e_i}(\mathbf{K})$. By convexity,
$A=n^{-1}\sum_i e_ix_i\trans$ belongs to $\mathbf{K}$. Its rows are
$x_i\trans/n$, so $|\det(x_1,\ldots,x_n)|=n^n|\det A|\le n^n$.
Lemma~\ref{lem:vecdet} bounds the maximum of the vector determinant
from below by the product in \eqref{eq:frametest}. Since that product
is at least $n^n$, equality holds throughout. The equality case of the
lemma gives
$E_{e_i}(\mathbf{K})=a_iTB_2^n$, with $a_i>0$, $T\in\GL$, $\det T=1$,
and $\prod_i a_i=n^n$. Multiplying on the left by $\diag(n/a_1,\ldots,n/a_n)$
and on the right by $T^{-\mathsf T}$ makes each coordinate section
$nB_2^n$ and preserves the normalization. For every $U\in\OO$ the
matrices $ne_i(U\trans e_i)\trans$ now belong to the transformed body.
Their average is $U$. By \eqref{eq:contactslab}--\eqref{eq:nucleardual}
the transformed body is $n\nball$. Transposition preserves volume,
the determinant and $n\nball$, which proves the last assertion.
\end{proof}

\subsection{Extremizers invariant under coordinate row reflections}
\label{ssec:rowsigns}

Suppose $R_{e_i^\perp}\mathbf{K}=\mathbf{K}$ for each $i$. For such a body
the section $E_{e_i}(\mathbf{K})$ equals its row projection
$\{A\trans e_i:A\in\mathbf{K}\}$. Indeed, averaging all sign changes
of the rows other than $i$ retains the $i$th row and sets all the others
to zero. In particular each section has interior. This observation
also identifies its behavior under column symmetrization.

\begin{proposition}\label{prop:rowsigns}
Every normalized extremizer invariant under all coordinate row
reflections belongs to the orbit in \eqref{eq:convexext}.
\end{proposition}
\begin{proof}
Fix a unit vector $v$ and let $P_i$ denote the orthogonal
projection onto the subspace of matrices supported on the
$i$th row. By convexity and row-sign invariance,
$P_i\mathbf K\subseteq\mathbf K$.

Since $P_i$ acts by left multiplication, it commutes with
the right multiplications involved in the definition of
column symmetrization. In particular, matrices with a
common column base are mapped by $P_i$ to matrices with
a common column base. Thus,
\[
 P_i S_v^{\mathrm{col}}\mathbf K
 \subseteq S_v^{\mathrm{col}}(P_i\mathbf K).
\]
The reverse inclusion follows from monotonicity, since
$P_i\mathbf K\subseteq\mathbf K$ and
$S_v^{\mathrm{col}}(P_i\mathbf K)$ is contained in the
range of $P_i$.

Under the natural identification $x\mapsto e_ix\trans$,
column symmetrization on the range of $P_i$ is precisely
ordinary Steiner symmetrization in direction $v$, which we
denote by $\operatorname{St}_v$. Indeed,
two matrices in this subspace have a common column base
if and only if the corresponding vectors have the same
projection onto $v^\perp$. Hence, for each $y\in v^\perp$,
a segment $\{y+tv:t\in[a,b]\}$ is replaced by
\[
 \left\{y+rv:
 -\frac{b-a}{2}\leq r\leq\frac{b-a}{2}\right\},
\]
that is, by the centered segment of the same length.

Finally, column symmetrization preserves row-sign
invariance, since left multiplication by a row reflection
commutes with the right multiplications in its definition.
Thus, sections and projections coincide both for
$\mathbf K$ and for $S_v^{\mathrm{col}}\mathbf K$, and
we obtain
\[
 E_{e_i}(S_v^{\mathrm{col}}\mathbf K)
 =\operatorname{St}_v E_{e_i}(\mathbf K).
\]
Since Steiner symmetrization preserves volume, all the
volumes in \eqref{eq:frametest} are preserved by every
column symmetrization.

Choose a Frobenius ball containing $\mathbf{K}$. In that ball
consider all normalized extremizers with these row symmetries
and these $n$ prescribed row volumes. This nonempty family is
compact: row symmetry is closed, volume and $D$ are continuous
on convex compact sets, and the row sections coincide with
linear projections, which are Hausdorff continuous. Since every member of the family has the same positive
volume $|n\nball|$, continuity of volume ensures
that every Hausdorff limit has nonempty interior.

Now select a member $\mathbf{J}$ minimizing $w_2^2$. We claim
that $S_v^{\mathrm{col}}\mathbf{J}$ belongs to the same family
for every unit vector $v$. Indeed, since $\mathbf{J}$ is a normalized extremizer,
$D(\mathbf{J})=1$ and $|\mathbf{J}|=|n\nball|$.
Since column symmetrization does not decrease volume
or increase $D$, the sharp inequality yields
\[
 |n\nball|=|\mathbf{J}|
 \leq |S_v^{\mathrm{col}}\mathbf{J}|
 \leq |n\nball|D(S_v^{\mathrm{col}}\mathbf{J})^n
 \leq |n\nball|.
\]
Thus all inequalities are equalities, and consequently
$|S_v^{\mathrm{col}}\mathbf{J}|=|\mathbf{J}|$ and
$D(S_v^{\mathrm{col}}\mathbf{J})=1$.
Hence $S_v^{\mathrm{col}}\mathbf{J}$ is again a
normalized extremizer.
Moreover, by the column version of Lemma~\ref{lem:symbasic}(a),
it remains in the same Frobenius ball, and, as shown above,
it retains both the row symmetries and the prescribed row
volumes.

Since row-sign invariance implies $\mathbf{J}=-\mathbf{J}$,
the column version of \eqref{eq:energydrop} and minimality
give $\mathbf{J}=\mathbf{J}R_{v^\perp}$ for every $v$.
As orthogonal reflections generate the orthogonal group,
$\mathbf{J}$ is invariant under all right orthogonal
multiplications.

If $T$ is a contact of $\mathbf{J}$, so is $TU$ for every $U\in\OO$.
By \eqref{eq:contactslab} and \eqref{eq:nucleardual},
$\norm{T^{-1}A}_{\mathbf{S}_1}\le n$ for every $A\in\mathbf{J}$.
Consequently $\mathbf{J}\subset T(n\nball)$. As $|\det T|=1$,
these two bodies have the same volume and are equal. The projection
of $T(n\nball)$ onto row $i$ is a ball of radius $n|T\trans e_i|$.
Indeed $\{A\trans z:A\in n\nball\}=n|z|B_2^n$: the inclusion
follows from the operator norm bound, and rank-one matrices attain
every point of the ball. Using the prescribed row volumes and then
Hadamard's inequality gives
\[
 \prod_i\vrad(E_{e_i}(\mathbf{K}))
 =n^n\prod_i|T\trans e_i|\ge n^n|\det T|=n^n.
\]
Lemma~\ref{lem:frametest} applies to $\mathbf{K}$ itself.
\end{proof}

\subsection{Recovering an extremizer from a row symmetrization}
\label{ssec:inverse}

We now reverse the finite sequence of symmetrizations from
Section~\ref{ssec:nonsym}. Our goal is to recover the volumes
of the column sections of the body before each row symmetrization.
The first step is to show that whenever row symmetrization
preserves the total volume, each fiber over an interior base
is a translate of the corresponding symmetrized fiber.
We shall then determine the direction of these translations
at rank-one bases.

\begin{lemma}\label{lem:translatedfibers}
Let $\mathbf{K}$ be a convex body in $\M$ and assume that
\[
 |\mathbf{K}|=|S_{e_1}\mathbf{K}|.
\]
Then, for every $Z\in\operatorname{int}(Z(\mathbf{K}))$,
there exists a vector $c(Z)\in\mathbb{R}^n$ such that
\[
 \mathbf{K}_Z
 =c(Z)+(S_{e_1}\mathbf{K})_Z.
\]
\end{lemma}

\begin{proof}
By the definition of row symmetrization, $\mathbf{K}$
and $S_{e_1}\mathbf{K}$ have the same base
projection and, for every $Z\in Z(\mathbf{K})$,
\[
 (S_{e_1}\mathbf{K})_Z
 =\frac12(\mathbf{K}_Z-\mathbf{K}_Z).
\]
The Brunn--Minkowski inequality therefore gives
\[
 |(S_{e_1}\mathbf{K})_Z|^{1/n}
 \geq
 \frac12|\mathbf{K}_Z|^{1/n}
 +\frac12|-\mathbf{K}_Z|^{1/n}
 =|\mathbf{K}_Z|^{1/n}.
\]
On the other hand, by Fubini's theorem and our assumption
on the total volumes,
\[
 0=|S_{e_1}\mathbf{K}|-|\mathbf{K}|
 =\int_{Z(\mathbf{K})}
 \bigl(|(S_{e_1}\mathbf{K})_Z|
       -|\mathbf{K}_Z|\bigr)\,dZ.
\]
Since the integrand is nonnegative, we conclude that
$|(S_{e_1}\mathbf{K})_Z|=|\mathbf{K}_Z|$
for almost every $Z\in Z(\mathbf{K})$.

We next show that this equality holds at every interior
base. By convexity, for any $Z_1,Z_2\in Z(\mathbf{K})$
and $t\in[0,1]$, we have
\[
 (1-t)\mathbf{K}_{Z_1}+t\mathbf{K}_{Z_2}
 \subseteq\mathbf{K}_{(1-t)Z_1+tZ_2}.
\]
It follows from the Brunn--Minkowski inequality that
the function $Z\mapsto|\mathbf{K}_Z|^{1/n}$ is concave
on $Z(\mathbf{K})$ and hence continuous in its interior.
The same argument applies to
$Z\mapsto|(S_{e_1}\mathbf{K})_Z|^{1/n}$,
since $S_{e_1}\mathbf{K}$ is also a
convex body. As these two continuous functions agree
almost everywhere, they agree everywhere in
$\operatorname{int}(Z(\mathbf{K}))$.

Now fix $Z\in\operatorname{int}(Z(\mathbf{K}))$.
Since the projection of the interior of a convex body
coincides with the interior of its projection, the fiber
$\mathbf{K}_Z$ has nonempty interior in $\mathbb{R}^n$.
Moreover, by what we have just proved,
\[
 \left|\frac12(\mathbf{K}_Z-\mathbf{K}_Z)\right|
 =|\mathbf{K}_Z|.
\]
The equality condition in the Brunn--Minkowski inequality
implies that $\mathbf{K}_Z$ and $-\mathbf{K}_Z$ are
homothetic. Since they have the same positive volume,
they must be translates of each other. Thus there exists
$c(Z)\in\mathbb{R}^n$ such that
$-\mathbf{K}_Z=\mathbf{K}_Z-2c(Z)$. Consequently,
\[
 (S_{e_1}\mathbf{K})_Z
 =\frac12(\mathbf{K}_Z-\mathbf{K}_Z)
 =\mathbf{K}_Z-c(Z),
\]
which proves the assertion.
\end{proof}

\begin{lemma}\label{lem:rankoneinverse}
If $\mathbf{K}$ is a normalized extremizer and
$S_{e_1}\mathbf{K}=n\nball$, then, for every unit $v\in\R^n$,
\[
 |E_v(\mathbf{K}\trans)|=|nB_2^n|.
\]
In particular, by Lemma \ref{lem:frametest}, the set $\mathbf{K}$ belongs to the orbit in \eqref{eq:convexext}.
\end{lemma}

\begin{proof}
Since $\mathbf{K}$ is a normalized extremizer and
$S_{e_1}\mathbf{K}=n\nball$, we have
$|\mathbf{K}|=|S_{e_1}\mathbf{K}|$.
Hence, by Lemma~\ref{lem:translatedfibers}, for every
interior base $Z$ there exists a vector $c(Z)\in\R^n$
such that
\begin{equation}\label{eq:translatedfiber}
 \mathbf{K}_Z=c(Z)+(n\nball)_Z.
\end{equation}

The base projection is the same for
$\mathbf{K}$ and $S_{e_1}\mathbf{K}=n\nball$ and
equals $\{Z\in\Mr:\norm Z_{\mathbf{S}_1}\le n\}$.
Here the rectangular trace norm is the sum of the
singular values of $Z$: deleting a row contracts the
trace norm, and appending a zero row preserves it.

Fix $v\in S^{n-1}$ and $b\in\R^{n-1}$ with $0<s:=|b|<n$,
and set $Z=bv\trans$. Since $\norm Z_{\mathbf{S}_1}=s<n$,
$Z$ is an interior base. We show that
\begin{equation}\label{eq:parallelcenter}
 c(bv\trans)\in\R v.
\end{equation}
For a unit $w\perp v$, choose $V\in\Mr$ whose restriction
to $w^\perp$ is an isometry onto $\R^{n-1}$ taking $v$
to $b/s$, and put $Vw=0$.
Then $U=\srb wV$ is orthogonal and hence belongs to
$n\nball=S_{e_1}\mathbf{K}$. By the definition of row
symmetrization, there exists $d\in\R^n$ such that
$T_\pm=\srb{(d\pm w)}V\in\mathbf{K}$, by taking
the midpoint of a pair of first rows whose half-difference
is $w$.

By linearity of the determinant in the first row,
\[
 \det T_\pm=\det\srb dV\pm\det\srb wV.
\]
Since $D(\mathbf{K})=1$ and $|\det U|=1$, we have
\[
 \left|\det\srb dV\pm\det U\right|\leq 1,
\]
which forces $\det\srb dV=0$. As the rows of $V$ are
linearly independent, $d$ belongs to their linear span.
Thus $d=V\trans m$ for some $m\in\R^{n-1}$.
Moreover, $|\det T_\pm|=1$, so both $T_+$ and $T_-$
are contacts.

For $\varepsilon\in\{-1,1\}$, note that
$T_\varepsilon=\left(\begin{smallmatrix}
\varepsilon&m\trans\\0&I
\end{smallmatrix}\right)U$.
Multiplication by its inverse gives, for $A=\srb rZ$,
\[
 \tr(T_\varepsilon^{-1}A)
 =\varepsilon\ip wr+\tr(V\trans Z)
 -\varepsilon m\trans Zw.
\]
Our choice of $Z$ gives $Zw=0$ and
$\tr(V\trans Z)=\ip b{Vv}=s$.
The two contact inequalities thus place $\mathbf{K}_Z$
in the slab $|\ip wr|\le n-s$. On the other hand,
$(n\nball)_Z$ contains both $\pm(n-s)w$: the matrices
obtained by appending those rows to $bv\trans$ have
trace norm $(n-s)+s=n$, since $w\perp v$.
Translating both points by $c(Z)$ must keep them in
that slab. This forces $\ip w{c(Z)}=0$ for every
$w\perp v$, proving \eqref{eq:parallelcenter}.

Write $y=(t,b)$ with $t\in\R$ and $b\in\R^{n-1}$. Then $yv\trans$
has first row $tv\trans$ and base $bv\trans$, so $y\in E_v(\mathbf{K}\trans)$
if and only if $tv\in\mathbf{K}_{bv\trans}$. Thus the chord of
$E_v(\mathbf{K}\trans)$ above $b$ is $\{t\in\R:tv\in\mathbf{K}_{bv\trans}\}$.
For $0<|b|<n$, \eqref{eq:translatedfiber} and \eqref{eq:parallelcenter}
show that this chord is a translate of the corresponding chord
$\{t\in\R:tv\in(n\nball)_{bv\trans}\}$ of $E_v\bigl((n\nball)\trans\bigr)$.
Since $\norm{yv\trans}_{\mathbf{S}_1}=|y|$, we have
$E_v\bigl((n\nball)\trans\bigr)=nB_2^n$, and this chord has length
$2\sqrt{n^2-|b|^2}$. There is no chord for $|b|>n$, and the sets
$\{b=0\}$ and $\{|b|=n\}$ have zero $(n-1)$-dimensional measure.
Fubini's theorem therefore gives
$|E_v(\mathbf{K}\trans)|=|E_v((n\nball)\trans)|=|nB_2^n|$.
Taking $v=e_i$ gives \eqref{eq:frametest} for $\mathbf{K}\trans$
and concludes the proof.
\end{proof}

\begin{proof}[Completion of the proof of Theorem~\ref{main:convex}]
By a dilation we may assume that $\mathbf{K}$ is a normalized extremizer.
Set $\mathbf{K}_0=\mathbf{K}$ and $\mathbf{K}_k=S_{e_k}\mathbf{K}_{k-1}$ for
$k=1,\ldots,n$. By Lemma~\ref{lem:symbasic} and \eqref{eq:convexmain},
every $\mathbf{K}_k$ is a normalized extremizer. As shown in
Section~\ref{ssec:nonsym}, $\mathbf{K}_n$ is invariant under all
coordinate row reflections, so Proposition~\ref{prop:rowsigns} places
it in the orbit \eqref{eq:convexext}. It therefore suffices to prove
the following claim and apply it successively for $k=n,n-1,\ldots,1$.

\smallskip
\noindent\emph{Claim.} Let $\mathbf{K}$ be a normalized extremizer and
$1\le k\le n$. If $S_{e_k}\mathbf{K}$ belongs to the orbit
\eqref{eq:convexext}, so does $\mathbf{K}$.

\smallskip
Let $P\in\OO$ be a permutation matrix with $Pe_k=e_1$. By
Lemma~\ref{lem:equivariance}, $S_{e_1}(P\mathbf{K})=P\,S_{e_k}\mathbf{K}$,
and both the orbit and the class of normalized extremizers are
invariant under left multiplication by $P$. We may therefore assume
$k=1$ and write
\[
 S_{e_1}\mathbf{K}=S(n\nball)R\trans,\qquad S,R\in\GL.
\]
Since $S_{e_1}\mathbf{K}$ is a normalized extremizer,
$|\det S\det R|=1$.

\emph{Normalizing $S$.} The body $S_{e_1}\mathbf{K}$ is invariant under
left multiplication by $R_1$, so $M=S^{-1}R_1S$ satisfies
$M(n\nball)=n\nball$. Hence $\norm{MA}_{\mathbf{S}_1}=\norm A_{\mathbf{S}_1}$
for every $A$, and testing on $A=xy\trans$ gives $|Mx|=|x|$ for every
$x\in\R^n$. Thus $M$ is orthogonal, and from $R_1S=SM$ we get
$R_1SS\trans R_1=SS\trans$. Consequently the positive square root
$H=(SS\trans)^{1/2}$ commutes with $R_1$, that is,
$H=\diag(h,H')$ with $h>0$ and $H'$ positive definite. By the polar
decomposition $S=HU$ with $U\in\OO$, and since $U(n\nball)=n\nball$,
\[
 S_{e_1}\mathbf{K}=H(n\nball)R\trans.
\]

\emph{Change of variables.} Let $\Phi(A)=H^{-1}AR^{-\mathsf T}$. In the
block notation \eqref{eq:decomp},
\[
 \Phi\rb rZ=\rb{\bigl(h^{-1}R^{-1}r\bigr)}{(H')^{-1}ZR^{-\mathsf T}},
\]
so $\Phi$ maps matrices with a common base to matrices with a common
base and commutes with left multiplication by $R_1$. Therefore
$\Phi(S_{e_1}\mathbf{K})=S_{e_1}(\Phi\mathbf{K})$. Moreover,
$|\det\Phi(A)|=|\det A|$ and $\Phi$ preserves volume, because
$|\det H\det R|=|\det S\det R|=1$. Hence $\Phi\mathbf{K}$ is a
normalized extremizer with $S_{e_1}(\Phi\mathbf{K})=n\nball$.

By Lemma~\ref{lem:rankoneinverse}, $\Phi\mathbf{K}=S'(n\nball)R'^{\mathsf T}$
for some $S',R'\in\GL$, and therefore
$\mathbf{K}=(HS')(n\nball)(RR')\trans$ belongs to the orbit
\eqref{eq:convexext}. This proves the claim and completes the proof.
\end{proof}

\section{Proof of Theorem~\ref{main:meas}}\label{sec:thmB}

For measurable sets, we retain the fiber symmetrization from
Section~\ref{ssec:sym}, but work first with the unnormalized Gaussian
measure
\[
 \mu_\varepsilon(\mathbf{E})=\int_{\mathbf{E}}
 e^{-\varepsilon\norm A_F^2}\,dA,\qquad \varepsilon>0.
\]
The strict log-concavity of the Gaussian density will allow us to
recover the symmetries of a maximizing tuple directly. Convex
averaging is then replaced by logarithmic interpolation of singular
values.

\subsection{Selecting orthogonally invariant sets}
\label{ssec:selection}

We first record the effect of symmetrization on Gaussian measure.
Write $\nu_\varepsilon$ for the measure on $\R^n$ with density
$e^{-\varepsilon|r|^2}$. If $F\subset\R^n$ is compact and
$\widetilde F=(F-F)/2$, the Pr\'ekopa--Leindler inequality gives
$\nu_\varepsilon(\widetilde F)\ge\nu_\varepsilon(F)$. Indeed, the functions
\[
 f(x)=e^{-\varepsilon|x|^2}\ind_F(x),\quad
 g(x)=e^{-\varepsilon|x|^2}\ind_{-F}(x),\quad
 h(x)=e^{-\varepsilon|x|^2}\ind_{\widetilde F}(x)
\]
satisfy $h((x+y)/2)\ge(f(x)g(y))^{1/2}$, and $f$ and $g$ have
the same integral.

Suppose that $\nu_\varepsilon(\widetilde F)=\nu_\varepsilon(F)>0$.
We use Dubuc's characterization of the equality case of the
Pr\'ekopa--Leindler inequality \cite{Dubuc}, in the following form.
Let $\lambda\in(0,1)$ and let $f,g,h\colon\R^n\to[0,\infty)$ be
integrable functions such that
$h((1-\lambda)x+\lambda y)\ge f(x)^{1-\lambda}g(y)^{\lambda}$ for all
$x,y\in\R^n$ and
$\int h=\bigl(\int f\bigr)^{1-\lambda}\bigl(\int g\bigr)^{\lambda}>0$.
Then there exist a log-concave function $\phi$, a number $m>0$ and a
vector $z\in\R^n$ such that, almost everywhere,
\[
 h=\phi,\qquad
 f(x)=m^{\lambda}\phi(x+\lambda z),\qquad
 g(y)=m^{-(1-\lambda)}\phi\bigl(y-(1-\lambda)z\bigr).
\]
In our situation $\lambda=\tfrac12$ and
$\int f=\int g=\nu_\varepsilon(F)=\nu_\varepsilon(\widetilde F)=\int h$. Hence
$m^{1/2}\int h=\int f=\int h$, so $m=1$, and with $a=-z/2$ we obtain
$f(x)=h(x-a)$ for almost every $x\in\R^n$. For almost
every $x\in F$ this gives $|x|^2=|x-a|^2$, or
$2\langle x,a\rangle=|a|^2$. Since $F$ has positive measure,
$a=0$. Hence $F$ agrees almost everywhere with $\widetilde F$ and, in
particular, with $-F$.

Using the block notation \eqref{eq:decomp} and
$\bigl\|\srb rZ\bigr\|_F^2=|r|^2+\norm Z_F^2$, Fubini's theorem
now gives, for every compact $\mathbf{K}$,
\[
 \mu_\varepsilon(S_{e_1}\mathbf{K})
 =\int e^{-\varepsilon\norm Z_F^2}
 \nu_\varepsilon\bigl((\mathbf{K}_Z-\mathbf{K}_Z)/2\bigr)\,dZ
 \ge\mu_\varepsilon(\mathbf{K}).
\]
If equality holds, the fiberwise inequality is an equality almost
everywhere. The preceding argument applies to positive-measure
fibers, while zero-measure fibers already agree with their
reflections up to null sets. Consequently,
$|\mathbf{K}\sym R_1\mathbf{K}|=0$.
Orthogonal changes of coordinates and transposition give the
analogous conclusions for all row and column symmetrizations.

\begin{lemma}\label{lem:invariantselection}
Let $\varepsilon>0$ and let $\mathbf{K}_1,\ldots,\mathbf{K}_n$ be
compact subsets of $\M$ of positive measure with
$\Delta(\mathbf{K}_1,\ldots,\mathbf{K}_n)\le1$. There are compact
sets $\mathbf{F}_j$, invariant under left and right multiplication
by orthogonal matrices, such that
\[
 \Delta(\mathbf{F}_1,\ldots,\mathbf{F}_n)\le1,\qquad
 \prod_j\mu_\varepsilon(\mathbf{F}_j)\ge
 \prod_j\mu_\varepsilon(\mathbf{K}_j).
\]
\end{lemma}

\begin{proof}
Choose $\rho>0$ with all $\mathbf{K}_j\subset\rho\mathbf{B}_2^{n^2}$.
The space of nonempty compact subsets of this ball is compact in
the Hausdorff metric (Blaschke selection theorem). The function
$\Delta$ is continuous on tuples of such sets, because Minkowski
sums converge in Hausdorff distance and the determinant is uniformly
continuous on $n\rho\mathbf{B}_2^{n^2}$. The measure $\mu_\varepsilon$
is upper semicontinuous: Hausdorff convergence places the sets in
arbitrarily small closed neighborhoods of the limit, whose measures
decrease to the measure of the limit.

It follows that the product of the Gaussian measures attains a
positive maximum among compact tuples in $\rho\mathbf{B}_2^{n^2}$
with $\Delta\le1$. Let $(\mathbf{C}_j)$ be a maximizing tuple.
Symmetrize all the $\mathbf{C}_j$ simultaneously with $S_u$.
By Lemma~\ref{lem:equivariance} and orthogonal invariance of the
Gaussian measure, we may assume $u=e_1$. The determinant identity
in the proof of Lemma~\ref{lem:symbasic}, applied to sums of pairs
with matching bases, shows that $\Delta$ cannot increase. The
symmetrized sets also remain in $\rho\mathbf{B}_2^{n^2}$.
Since none of their Gaussian measures decreases, maximality and
positivity force $\mu_\varepsilon(S_u\mathbf{C}_j)=
\mu_\varepsilon(\mathbf{C}_j)$ for every $j$. By the equality
argument above, $\mathbf{C}_j=R_{u^\perp}\mathbf{C}_j$ up to a
null set. Column symmetrizations similarly give
$\mathbf{C}_j=\mathbf{C}_jR_{u^\perp}$ up to a null set.

Finally set $\mathbf{F}_j=\supp(\ind_{\mathbf{C}_j}\,dA)$.
This is a compact subset of $\mathbf{C}_j$ of the same Lebesgue
and Gaussian measures. Since the reflected sets define the same
measures, their supports coincide. Thus
$\mathbf{F}_j=R_{u^\perp}\mathbf{F}_j=\mathbf{F}_jR_{u^\perp}$
exactly, for every $u$. Reflections generate $\OO$, and the desired
invariance follows. Taking subsets cannot increase $\Delta$.
\end{proof}

\subsection{The Gaussian density in logarithmic singular values}
\label{ssec:jacobian}

Let $W=\{t\in\R^n:t_1>\cdots>t_n\}$. For a compact set
$\mathbf{F}$ invariant under left and right orthogonal multiplication,
its logarithmic singular-value profile is
\[
 L_{\mathbf{F}}=\{t\in W:\diag(e^{t_1},\ldots,e^{t_n})\in\mathbf{F}\}.
\]
Singular matrices and matrices with repeated singular values form
a null set, so this profile determines the Gaussian measure of
$\mathbf{F}$.

\begin{lemma}\label{lem:jacobian}
There is a constant $c_n>0$, depending only on $n$, such that
\begin{equation}\label{eq:jacobian}
 \mu_\varepsilon(\mathbf{F})=c_n\int_{L_{\mathbf{F}}}
 w_{n,\varepsilon}(t)\,dt,
\end{equation}
where
\[
 w_{n,\varepsilon}(t)=
 \exp\Bigl(n\sum_i t_i-\varepsilon\sum_i e^{2t_i}\Bigr)
 \prod_{i<k}2\sinh(t_i-t_k).
\]
Extended by zero outside $W$, the function $w_{n,\varepsilon}$ is
log-concave.
\end{lemma}

\begin{proof}
Let $\mathbf{s}(A)=(s_1(A),\ldots,s_n(A))$ denote the singular values
of $A\in\M$ in decreasing order, and let $\tau$ be the image of
Lebesgue measure under $\mathbf{s}$, that is,
$\tau(B)=|\{A\in\M:\mathbf{s}(A)\in B\}|$ for Borel sets
$B\subset\R^n$. We first show that
\begin{equation}\label{eq:svdjacobian}
 d\tau(s)=c_n\prod_{i<k}(s_i^2-s_k^2)\,
 \ind_{\{s_1>\cdots>s_n>0\}}(s)\,ds
\end{equation}
for a constant $c_n>0$ depending only on $n$. This is the Jacobian of
the singular value decomposition; for completeness we derive it from
the Wishart density.

Let $G$ be an $n\times n$ matrix with independent standard real
Gaussian entries, so that $G$ has density
$(2\pi)^{-n^2/2}e^{-\norm A_F^2/2}$. Since
$\norm A_F^2=\sum_i s_i(A)^2=|\mathbf{s}(A)|^2$, the law of
$\mathbf{s}(G)$ is $(2\pi)^{-n^2/2}e^{-|s|^2/2}\,d\tau(s)$.
On the other hand, the classical Wishart density
\cite[formula (4.5)]{EdelmanRao} gives the joint density of the
ordered eigenvalues $\lambda_1>\cdots>\lambda_n>0$ of $GG\trans$,
up to a constant depending only on $n$, as
\[
 e^{-\frac12\sum_i\lambda_i}\prod_i\lambda_i^{-1/2}
 \prod_{i<k}(\lambda_i-\lambda_k).
\]
Writing $\lambda_i=s_i^2$, we have
$\lambda_i^{-1/2}d\lambda_i=2\,ds_i$. Hence the law of $\mathbf{s}(G)$
has density $C_ne^{-|s|^2/2}\prod_{i<k}(s_i^2-s_k^2)$ on
$\{s_1>\cdots>s_n>0\}$, where $C_n$ depends only on $n$, and the
complement of this cone is $\tau$-null. Comparing the two expressions
for the law of $\mathbf{s}(G)$ and dividing by the positive function
$e^{-|s|^2/2}$ gives \eqref{eq:svdjacobian} with
$c_n=(2\pi)^{n^2/2}C_n$.

Identity \eqref{eq:svdjacobian} concerns Lebesgue measure itself and
involves no Gaussian weight; this is why $c_n$ does not depend on
$\varepsilon$. Indeed, since $\mathbf{F}$ is invariant under left and
right orthogonal multiplication, the singular value decomposition
shows that $A\in\mathbf{F}$ if and only if
$\diag(\mathbf{s}(A))\in\mathbf{F}$. Together with
$\norm A_F^2=|\mathbf{s}(A)|^2$, this gives, for every $\varepsilon>0$,
\[
 \mu_\varepsilon(\mathbf{F})
 =\int\ind_{\mathbf{F}}(\diag(s))\,e^{-\varepsilon|s|^2}\,d\tau(s)
 =c_n\int_{\{s_1>\cdots>s_n>0:\ \diag(s)\in\mathbf{F}\}}
 e^{-\varepsilon\sum_i s_i^2}\prod_{i<k}(s_i^2-s_k^2)\,ds.
\]

With $s_i=e^{t_i}$, use
$s_i^2-s_k^2=2e^{t_i+t_k}\sinh(t_i-t_k)$. Each $t_i$ appears in
$n-1$ pairs, and $ds_i=e^{t_i}dt_i$ contributes another factor
$e^{t_i}$. This proves \eqref{eq:jacobian}. Finally,
\[
 \log w_{n,\varepsilon}(t)=n\sum_i t_i-\varepsilon\sum_i e^{2t_i}
 +\sum_{i<k}\log\bigl(2\sinh(t_i-t_k)\bigr).
\]
The first term is linear, the second is concave, and the last is
concave since $(\log\sinh x)''=-\sinh(x)^{-2}<0$ for $x>0$.
Extension by zero outside the convex cone $W$ preserves log-concavity.
\end{proof}

\subsection{A geometric mean of singular-value profiles}
\label{ssec:profiles}

The determinant constraint places the mean of the logarithmic
profiles inside the profile of $\nball$. This replaces the convex
averaging used in Proposition~\ref{prop:symmetricineq}.

\begin{lemma}\label{lem:profiles}
Suppose $\mathbf{F}_1,\ldots,\mathbf{F}_n$ are invariant under left and right
orthogonal multiplication and $\Delta(\mathbf{F}_1,\ldots,\mathbf{F}_n)\le1$. If
$t^{(j)}\in L_{\mathbf{F}_j}$ for $j=1,\ldots,n$, then
\begin{equation}\label{eq:profileconstraint}
 \sum_{i=1}^n
 \exp\Bigl(\frac1n\sum_{j=1}^n t_i^{(j)}\Bigr)
 \le1.
\end{equation}
\end{lemma}

\begin{proof}
For this proof only, index the sets and singular values by
$0,\ldots,n-1$, with indices taken modulo $n$. Write
$s_k^{(j)}=e^{t_k^{(j)}}$. By orthogonal invariance, the diagonal
matrix $D_j$ with entries $(D_j)_{ii}=s_{i+j}^{(j)}$ belongs to
$\mathbf{F}_j$. The determinant constraint therefore gives
\[
 1\ge\det\Bigl(\sum_j D_j\Bigr)
 =\prod_i\Bigl(\sum_j s_{i+j}^{(j)}\Bigr)
 =\prod_i\Bigl(\sum_k s_k^{(k-i)}\Bigr).
\]
Applying H\"older's inequality with all exponents equal to $n$,
we obtain
\[
 1\ge\prod_i\Bigl(\sum_k s_k^{(k-i)}\Bigr)^{1/n}
 \ge\sum_k\Bigl(\prod_i s_k^{(k-i)}\Bigr)^{1/n}
 =\sum_k\Bigl(\prod_j s_k^{(j)}\Bigr)^{1/n}.
\]
The last equality holds because, for each fixed $k$, the index
$k-i$ runs through all residues modulo $n$. This is precisely
\eqref{eq:profileconstraint}.
\end{proof}

\subsection{Proof of the inequality in Theorem~\ref{main:meas}}

\begin{proof}[Proof of \eqref{eq:measmain}]
Fix $\varepsilon>0$ and begin with compact sets
$\mathbf{K}_1,\ldots,\mathbf{K}_n$ of positive measure satisfying
$\Delta(\mathbf{K}_1,\ldots,\mathbf{K}_n)\le1$. Apply
Lemma~\ref{lem:invariantselection} to obtain invariant sets
$\mathbf{F}_j$, and write $L_j=L_{\mathbf{F}_j}$. Set
$P=\{t\in W:\sum_i e^{t_i}\le1\}$, the logarithmic profile of
$\nball$. Lemma~\ref{lem:profiles} says that the arithmetic mean
of one point from each $L_j$ lies in $P$. Consequently,
log-concavity of $w=w_{n,\varepsilon}$ gives, for all
$t^{(1)},\ldots,t^{(n)}\in\R^n$,
\[
 (w\ind_P)\Bigl(\frac1n\sum_jt^{(j)}\Bigr)
 \ge\prod_j\bigl((w\ind_{L_j})(t^{(j)})\bigr)^{1/n}.
\]
The Pr\'ekopa--Leindler inequality \cite{AGA} (in its $n$-function
form, with weights $1/n$) and \eqref{eq:jacobian} imply
\[
 \mu_\varepsilon(\nball)
 =c_n\int_Pw
 \ge c_n\prod_j\Bigl(\int_{L_j}w\Bigr)^{1/n}
 =\prod_j\mu_\varepsilon(\mathbf{F}_j)^{1/n}
 \ge\prod_j\mu_\varepsilon(\mathbf{K}_j)^{1/n}.
\]
All functions involved are measurable and integrable. By inner
regularity, the same inequality holds for measurable sets
$\mathbf{E}_j$ satisfying $\Delta(\mathbf{E}_1,\ldots,\mathbf{E}_n)\le1$.
Since $\mu_\varepsilon(\mathbf{E})\uparrow|\mathbf{E}|$ as
$\varepsilon\downarrow0$, monotone convergence yields
$|\nball|\ge\prod_j|\mathbf{E}_j|^{1/n}$. Taking $n$th roots
proves the normalized inequality.

For general finite positive $\Delta=\delta$, replace all sets by
$\delta^{-1/n}\mathbf{E}_j$. Matrix-space volume scales by
$\delta^{-n}$, which restores exactly \eqref{eq:measmain}.
The value $\Delta$ cannot be zero when all measures are positive:
after fixing the other summands, a nonzero determinant polynomial
cannot vanish on a set of positive measure. If $\Delta=\infty$
the assertion is trivial.
\end{proof}

For $\mathbf{K}_1=\cdots=\mathbf{K}_n=\nball$, the sum is $n\nball$ and its determinant maximum is one, attained at $I$. Thus the constant
$|\nball|^{1/n}$ is sharp, and the common left--right and zero-sum translation
invariances of \eqref{eq:measmain} give equality for every tuple in
\eqref{eq:tupleext}.

\subsection{Convex equality cases and Chen's fixed-coefficient
inequality}
\label{ssec:equalityB}

\begin{corollary}[Additive form for convex tuples]
\label{cor:additive}
For convex bodies $\mathbf{K}_1,\ldots,\mathbf{K}_n\subset\M$,
\begin{equation}\label{eq:additive}
 \Delta(\mathbf{K}_1,\ldots,\mathbf{K}_n)^{1/n}
 \ge
 \frac{\sum_{j=1}^n|\mathbf{K}_j|^{1/n^2}}
      {n\,|\nball|^{1/n^2}}.
\end{equation}
\end{corollary}

\begin{proof}
Since $\Delta(\mathbf{K}_1,\ldots,\mathbf{K}_n)=D(\mathbf{K}_1+\cdots+\mathbf{K}_n)$, inequality
\eqref{eq:convexmain} applied to the convex body $\mathbf{K}_1+\cdots+\mathbf{K}_n$
gives
\[
 \Delta(\mathbf{K}_1,\ldots,\mathbf{K}_n)^{1/n}
 \ge \frac{|\mathbf{K}_1+\cdots+\mathbf{K}_n|^{1/n^2}}
          {n\,|\nball|^{1/n^2}}.
\]
The Brunn--Minkowski inequality in dimension $n^2$ bounds
$|\mathbf{K}_1+\cdots+\mathbf{K}_n|^{1/n^2}$ from below by $\sum_j|\mathbf{K}_j|^{1/n^2}$.
The geometric-mean form \eqref{eq:measmain} follows from the
arithmetic--geometric mean inequality.
\end{proof}

\begin{proof}[Convex equality in Theorem~\ref{main:meas}]
Let $\mathbf{K}_1,\ldots,\mathbf{K}_n$ be convex bodies attaining equality in
\eqref{eq:measmain}, and put $\mathbf{L}=\sum_j\mathbf{K}_j$. Every inequality in the
proof of Corollary~\ref{cor:additive} must be an equality.
Arithmetic--geometric mean forces the volumes $|\mathbf{K}_j|$ to be equal;
Brunn--Minkowski makes the bodies homothetic, hence translates of
one body. Theorem~\ref{main:convex} identifies their sum as
$\mathbf{L}=S(n\nball)R\trans$. To identify the translations explicitly, write
$\mathbf{K}_j=Y_j+\mathbf{C}$ and $\overline Y=n^{-1}\sum_j Y_j$.
Then $n^{-1}\mathbf{L}=\overline Y+\mathbf{C}=S\nball R\trans$.
Thus $\mathbf{K}_j=(Y_j-\overline Y)+S\nball R\trans$, and the
translations sum to zero, as in \eqref{eq:tupleext}.
\end{proof}

\begin{proof}[Proof of Corollary~\ref{cor:chen}]
Theorems~\ref{main:convex} and~\ref{main:meas} give $\mathcal B_n$
and $\mathcal C_n$, respectively. Apply Theorem~\ref{main:meas} to
$\mathbf{E}_j=\lambda_j\mathbf{E}$ to obtain \eqref{eq:chenA} with
$\mathcal A_n=|\nball|^{1/n}$. Equal coefficients and $\mathbf{E}=\nball$
show that this uniform constant is optimal.
\end{proof}

When the coefficients $\lambda_j$ in Chen's inequality
\eqref{eq:chenA} are fixed, the convex class admits the following refinement of the uniform
constant $\mathcal A_n=|\nball|^{1/n}$.

\begin{corollary}[Fixed coefficients in the convex class]
\label{cor:fixedweights}
Fix nonzero real numbers $\lambda_1,\ldots,\lambda_n$. The best
constant, when $\mathbf{K}$ ranges over convex bodies, in
\[
 \Bigl(\prod_j|\lambda_j|\Bigr)|\mathbf{K}|^{1/n}
 \le\mathcal A_n^{\mathrm{conv}}(\lambda)
       \sup_{A_j\in \mathbf{K}}
       \Bigl|\det\sum_j\lambda_jA_j\Bigr|
\]
is
\begin{equation}\label{eq:fixedweights}
 \mathcal A_n^{\mathrm{conv}}(\lambda)
 =|\nball|^{1/n}\,
   \frac{n^n\prod_j|\lambda_j|}
        {(\sum_j|\lambda_j|)^n}.
\end{equation}
Equality holds exactly when
\[
 \mathbf{K}=Z+S\nball R\trans,\qquad
 S,R\in\GL,\quad Z\in\M,\quad
 \Bigl(\sum_j\lambda_j\Bigr)Z=0.
\]
\end{corollary}

\begin{proof}
Apply \eqref{eq:additive} to the bodies $\lambda_j\mathbf{K}$, whose volumes
are $|\lambda_j|^{n^2}|\mathbf{K}|$; this gives the inequality with the
constant \eqref{eq:fixedweights}. The body $\nball$ attains this
constant for every list of coefficients, since it is symmetric:
$\sum_j\lambda_j\nball=(\sum_j|\lambda_j|)\nball$.

For necessity, equality requires equality in the convex determinant
inequality \eqref{eq:convexmain} for $\mathbf{L}=\sum_j\lambda_j\mathbf{K}$ and in the
Brunn--Minkowski inequality. If all the $\lambda_j$ have the same
sign, then $\mathbf{L}=(\sum_j\lambda_j)\mathbf{K}$ and the assertion follows directly
from Theorem~\ref{main:convex}. If both signs occur, Brunn--Minkowski
equality makes $\mathbf{K}$ and $-\mathbf{K}$ homothetic, hence translates because they
have equal volume; thus $\mathbf{K}=Z+\mathbf{C}$ with $\mathbf{C}=-\mathbf{C}$. Now
\[
 \mathbf{L}=
 \Bigl(\sum_j\lambda_j\Bigr)Z
 +\Bigl(\sum_j|\lambda_j|\Bigr)\mathbf{C}.
\]
Theorem~\ref{main:convex} identifies $\mathbf{L}$ as an origin-symmetric image of
$n\nball$. Uniqueness of its center gives
$(\sum_j\lambda_j)Z=0$, and then identifies $\mathbf{C}$ as an image
$S\nball R\trans$. These conditions plainly suffice.
\end{proof}

\subsection*{Use of artificial intelligence}
This work grew out of our investigation of another problem, which led
us to ask how large the volume of a convex body of real square matrices
can be if the determinant of each of its elements is bounded by one in
absolute value. Both the formulation of the original problem and the central idea of approaching it through fiber
symmetrization of sets of matrices are due to the authors.
We only became aware of Chen's work later, through our
interactions with generative AI systems. 
Claude Fable 5.1 and ChatGPT-6 Astra were used
extensively in developing the proofs. Many of the technical arguments
in Sections~\ref{sec:thmA} and~\ref{sec:thmB} were first obtained
through interactions with these systems. We found the proofs initially
generated by these systems largely unreadable and were unable to follow
or verify the arguments in their original form. It took considerable
effort on the part of the authors to understand and verify the underlying
reasoning, as well as to reorganize and rewrite the arguments into
rigorous and human-readable proofs.
The argument based on rank-one sections and Petty's projection
inequality in the classification of the convex extremizers originated
with ChatGPT.
The authors take full responsibility for the correctness of the
mathematics and for the text.

\end{document}